\documentclass[11pt,a4paper]{article}
\usepackage[margin=25mm,headheight=14pt,headsep=14pt,footskip=26pt]{geometry}
\usepackage{amsmath,amssymb,amsthm,booktabs}
\usepackage{xcolor}
\definecolor{refblue}{HTML}{005F79}
\usepackage[colorlinks=true,linkcolor=black,citecolor=refblue,urlcolor=refblue]{hyperref}
\hypersetup{pdfauthor={Markus Faulhuber and Vignon Oussa},pdftitle={A real window with 33 dependent time-frequency shifts}}
\newtheorem{theorem}{Theorem}[section]
\newtheorem{lemma}[theorem]{Lemma}

\theoremstyle{remark}
\newtheorem{remark}[theorem]{Remark}
\newcommand{\R}{\mathbb R}
\newcommand{\C}{\mathbb C}

\newcommand{\Z}{\mathbb Z}
\newcommand{\cS}{\mathcal S}

\newcommand{\ii}{\mathrm i}

\newcommand{\Rea}{\operatorname{Re}}
\newcommand{\Ima}{\operatorname{Im}}

\newcommand{\la}{\langle}
\newcommand{\ra}{\rangle}
\newcommand{\arx}[1]{\href{https://arxiv.org/abs/#1}{arXiv:#1}}
\newcommand{\doi}[1]{\href{https://doi.org/#1}{doi:#1}}
\allowdisplaybreaks[1]
\makeatletter
\def\ps@paper{\def\@oddhead{\small\sffamily  M. Faulhuber and V. Oussa\hfil 33 shifts of a real window}%
\def\@oddfoot{\footnotesize\hfil\thepage\hfil}\let\@evenhead\@oddhead\let\@evenfoot\@oddfoot}
\makeatother
\begin{document}
\thispagestyle{plain}
\begin{center}
{\Large\bfseries A real window with 33 dependent time-frequency shifts\par}
\medskip
{\large Markus Faulhuber and Vignon Oussa\par}
\end{center}
\begin{abstract}
We construct a nonzero real-valued window in the Roumieu Gelfand--Shilov class $\cS^1_1(\R)$ with a linear dependence among 33 distinct time-frequency shifts. Every coefficient is nonzero. The points consist of three points on the time axis and fifteen reflected pairs, and the relation can be written as a real difference equation with six translations. We start from a four-point dependence for a complex window. After shifting the window and changing coordinates, we give a common annihilator of the window and its conjugate. Its support and all cancellations follow from elementary algebra.
\end{abstract}
\noindent{\small\textbf{2020 MSC.} 42C15.\quad
}

\section{The configuration}
For $z=(x,\omega)\in\R^2$ we use the Weyl operators
\[
 \rho(z)f(t)=e^{2\pi\ii\omega(t-x/2)}f(t-x),\qquad f\in L^2(\R).
\]
The Heil--Ramanathan--Topiwala (HRT) conjecture \cite{HRT96} asserted linear independence of any finite set of distinct shifts of a nonzero $L^2(\R)$ window. Faulhuber, Petersen, van Velthoven and Voigtlaender \cite{FPVV26} constructed a counterexample with twelve shifts. For complex windows, four suffice by \cite{Oussa26a,DDSWY26}, and three always give independence \cite{HRT96}. Exponential localization is obtained in \cite{JM26}. For real-valued windows, Guan and Okoudjou \cite[Corollary~B]{GO26} prove independence at $(0,0),(0,1),(s,0),(a,b)$ when $a b s\ne0$. Their result excludes the configurations in \cite{Oussa26a,DDSWY26} after translation and dilation.

A general argument converts complex examples to real ones by enlarging the set of shifts. Podoliako \cite[Corollary~2.7 and Theorem~2.10]{Pod} independently obtained this principle and a bound of 354 shifts for the two four-point examples. We obtain 33 by first shifting the input window and then choosing a reflection that interchanges two of the generators.

Set $\vartheta=\sqrt[3]{2}$, $\alpha=\vartheta-1$, $\beta=\vartheta^2-1$. For integers $i,j,m,n$ write
\begin{equation}\label{points}
 p_{ijmn}=\left(\frac{m+n-(i+j)(\alpha+\beta)}2,\,
                \frac{n-m+(i-j)(\alpha-\beta)}2\right).
\end{equation}
Let $\Lambda$ consist of the points \eqref{points} with
\begin{equation}\label{indices}
 0\le i,j\le3,\qquad 2\le i+j\le4,\qquad
 m,n\ge0,\qquad m+n\le4-i-j.
\end{equation}
\begin{theorem}\label{main}
    The set $\Lambda$ consists of 33 distinct points. There are a real-valued unit window $h\in\cS^1_1(\R)$ and coefficients $c_z\in\C\setminus\{0\}$ such that
    \begin{equation}\label{relation}
        \sum_{z\in\Lambda}c_z\rho(z)h=0,\qquad c_{(x,-\omega)}=\overline{c_{(x,\omega)}} .
    \end{equation}
\end{theorem}
In particular, if $N_{\R}$ is the least cardinality of a dependent system of distinct shifts of a nonzero real window, then $4\le N_{\R}\le33$. We make no minimality claim for $\Lambda$.

\section{Real and imaginary parts}\label{common}
Put $\sigma((x,\omega),(y,\nu))=\omega y-x\nu$, and write $\bar z=(x,-\omega)$ for $z=(x,\omega)$. The identities
\begin{equation}\label{product}
 \rho(z)\rho(w)=e^{\pi\ii\sigma(z,w)}\rho(z+w),\qquad
 C\rho(z)C=\rho(\bar z),\qquad Cg=\bar g,
\end{equation}
will be used throughout. We keep track of support in the algebra of finite formal sums of Weyl shifts, with multiplication given by \eqref{product}. This algebra acts on $L^2(\R)$, and we use the same notation for a sum and its action.

\begin{theorem}[Realification]\label{realification}
Suppose a nonzero $g\in L^2(\R)$ has dependent shifts at a finite set $\Lambda_0$. A single nonzero finite sum of shifts annihilates both $\Rea g$ and $\Ima g$. Its support can be taken in the additive group generated by $\Lambda_0\cup\overline{\Lambda_0}$.
\end{theorem}

\begin{proof}
    Let $\Gamma$ be this group. By assumption there are coefficients $c_z\in\C$, not all zero, with $\sum\limits_{z\in\Lambda_0}c_z\rho(z)g=0$. Let
    \[
     E=\sum_{z\in\Lambda_0}c_z\rho(z)
    \]
    be the corresponding formal sum, so that $E\ne0$ and $Eg=0$. By \eqref{product},
    \[
     E'=CEC=\sum_{z\in\Lambda_0}\overline{c_z}\,\rho(\bar z)
    \]
    is supported in $\overline{\Lambda_0}$, and $E'\bar g=CEg=0$. It therefore suffices to find formal sums $L,L'$ supported in $\Gamma$ with $LE=L'E'\ne0$. Such a common left multiple annihilates $g$ and $\bar g$, hence $\Rea g$ and $\Ima g$, and it is supported in $\Gamma$. We obtain it by a dimension argument.
    
    As a finitely generated torsion-free abelian group, $\Gamma$ is free. Hence there are $\gamma_1,\dots,\gamma_r\in\Gamma$ such that every $w\in\Gamma$ can be written uniquely as $w=\sum_{k=1}^r n_k\gamma_k$ with $n_k\in\Z$. Order $\Gamma$ lexicographically by the coefficient vectors $(n_1,\dots,n_r)$; this is a total order compatible with addition. In a product of two nonzero formal sums, the largest point of the support arises only from the product of the two leading terms. Its coefficient is therefore the product of the two leading coefficients, multiplied by a phase factor from \eqref{product}, and is therefore nonzero. Thus the algebra has no zero divisors.
    
    For $n\ge0$ let $\mathcal W_n$ be the space of formal sums supported in $\{\sum_k n_k\gamma_k : |n_k|\le n\}$, so that $\dim\mathcal W_n=(2n+1)^r$. Choose $\ell$ with $E,E'\in\mathcal W_\ell$. Since supports add under multiplication, the linear map
    \[
     \mathcal W_n\oplus\mathcal W_n\longrightarrow\mathcal W_{n+\ell},\qquad (L,L')\longmapsto LE-L'E',
    \]
    has a nontrivial kernel as soon as $2(2n+1)^r>(2n+2\ell+1)^r$, which holds for all large $n$. Let $(L,L')\ne(0,0)$ lie in the kernel. If $LE=0$, then $L=0$ because there are no zero divisors, and then $L'E'=0$ forces $L'=0$, which is impossible. Hence $LE=L'E'\ne0$.
\end{proof}

\subsection{The input window and its regularity}
We use the Roumieu convention. A function $g$ belongs to $\cS^1_1(\R)$ if
\[
 \sup_{t\in\R}|t^m g^{(n)}(t)|\le C D^{m+n}m!\,n!\qquad(m,n\ge0)
\]
for some $C,D>0$. Equivalently it extends holomorphically to a strip $|\Ima z|<a$ with $|g(z)|\le C'e^{-b|\Rea z|}$ for some $a,b>0$. Indeed, summing the derivative estimates with weights $b^m/m!$ for $bD<1$ gives exponential decay of each derivative. Taylor expansion gives the strip bound. Conversely, apply Cauchy's estimates on disks of a fixed smaller radius and use $t^m\le m!b^{-m}e^{bt}$ for $t\ge0$.

Shifts, conjugation on the real line, and multiplication by $e^{\pi\ii c t^2}$ for real $c$ preserve this class, after narrowing the strip if necessary. So does the Fourier transform $\mathcal F$ with phase $-2\pi\ii t\xi$. In the Fourier integral at $\xi+\ii\eta$, take $2\pi|\eta|<b/2$ and move the contour to imaginary part $-(a/2)\operatorname{sgn}\xi$. The integral is then bounded by a constant times $e^{-\pi a|\xi|}$.

Set
\[
 u=(1,0),\quad v=(0,1/2),\quad \zeta=(\alpha,\beta/2),\quad \eta=(\beta,\alpha/2),
 \qquad U=\rho(u),\quad V=\rho(v).
\]
Our existence input is \cite[Theorem~1.1, equation~(1.4)]{Oussa26b}. It gives $0\ne g\in\cS^1_1(\R)$ and $\lambda\in\C\setminus\{0\}$ satisfying
\begin{equation}\label{input}
 K\rho(\zeta)g=5\lambda g,\qquad K=5I+3U+3V .
\end{equation}
Theorem~\ref{realification} already gives a real example in this class. We now control the number of shifts by making the two relations share the same operator $K$.

\section{A common multiple with a reflection symmetry}\label{algebra}

\subsection{The two relations}
Let $\mathcal C_c f(t)=e^{\pi\ii c t^2}f(t)$ and put
\[
 M=\mathcal C_1\mathcal F\mathcal C_{1/2},\qquad
 S=\begin{pmatrix}1/2&1\\-1/2&1\end{pmatrix},\qquad
 R=S^{-1}\begin{pmatrix}1&0\\0&-1\end{pmatrix}S
   =\begin{pmatrix}0&2\\1/2&0\end{pmatrix}.
\]
Conjugating the Weyl operators by $\mathcal C_c$ and $\mathcal F$ gives the transformations $(x,\omega)\mapsto(x,\omega+cx)$ and $(x,\omega)\mapsto(\omega,-x)$, respectively. Hence $M\rho(z)M^{-1}=\rho(Sz)$. The antilinear involution $\Theta=M^{-1}CM$ induces $\kappa(P)=\Theta P\Theta$ on formal sums. It conjugates coefficients and sends $\rho(z)$ to $\rho(Rz)$. In particular it interchanges $U,V$ and interchanges $\rho(\zeta),\rho(\eta)$.

Take the shifted window $f=\rho(\zeta)g$. Since $\kappa(K)=K$, equation~\eqref{input} gives
\begin{equation}\label{tworels}
 (X-K)f=0,\qquad (Y-K)\Theta f=0,\qquad
 X=5\lambda\rho(-\zeta),\quad Y=\kappa(X)=5\bar\lambda\rho(-\eta).
\end{equation}
Write
\[
 A=e^{\pi\ii\alpha},\quad B=e^{\pi\ii\beta},\quad
 p=A/B,\qquad q=e^{\pi\ii(\beta^2-\alpha^2)}=-A^4B^{-3},
\]
where the last equality follows from $\beta^2-\alpha^2=1+4\alpha-3\beta$. By \eqref{product}, $UV=-VU$ and $XY=qYX$. Put
\begin{equation}\label{FT}
 F_{ij}=Y^jX^i,\qquad
 T_{ij}=F_{ij}KF_{ij}^{-1}=5I+3B^{-i}A^{-j}U+3A^iB^jV.
\end{equation}
At fixed $i+j$, increasing $i$ by one multiplies $T_{ij}-5I$ by $p$. Thus
\begin{equation}\label{affine}
 T_{21}+pT_{03}=(1+p)T_{12},\qquad
 T_{30}+pT_{12}=(1+p)T_{21}.
\end{equation}

\subsection{Ten coefficients}
Define $Q=\sum_{i,j}D_{ij}F_{ij}$ by Table~\ref{blocks}. Products are written in the order in which they occur in the algebra. Scalars in the table stand for multiples of $I$.

\begin{table}[!htb]
\centering
\renewcommand{\arraystretch}{1.32}
\setlength{\tabcolsep}{10pt}
\begin{tabular}{@{}ccccc@{}}
\toprule
 & $i=0$ & $i=1$ & $i=2$ & $i=3$\\ \midrule
$j=0$ & $0$ & $0$ & $T_{30}T_{20}$ & $-T_{30}$\\
$j=1$ & $0$ & $-q^2(pT_{12}+qT_{21})T_{11}$ & $pq^2T_{12}$ & $q^3$\\
$j=2$ & $pq^4T_{03}T_{02}$ & $q^4T_{21}$ & $-(1+p)q^4$ & $0$\\
$j=3$ & $-pq^4T_{03}$ & $pq^4$ & $0$ & $0$\\ \bottomrule
\end{tabular}
\caption{The coefficient $D_{ij}$ multiplying $Y^jX^i$ on the left.}\label{blocks}
\end{table}

\begin{lemma}\label{factor}
$Q$ is a common left multiple of $X-K$ and $Y-K$, and
$\kappa(Q)=p^{-1}q^{-4}Q$.
\end{lemma}
\begin{proof}
Write $Z_{ij}=F_{ij}(X-K)=F_{i+1,j}-T_{ij}F_{ij}$. In order from $j=0$ to $j=3$, the four row sums of Table~\ref{blocks}, including the factors $F_{ij}$, are
\begin{align*}
 &-T_{30}Z_{20},\\
 &q^2(pT_{12}+qT_{21})Z_{11}+q^3 Z_{21},\\
 &-q^4\big(pT_{03}Z_{02}+(1+p)Z_{12}\big),\\
 &pq^4 Z_{03}.
\end{align*}
Indeed, on expanding the third line, the coefficient of $F_{12}$ is $q^4((1+p)T_{12}-pT_{03})=q^4T_{21}$ by \eqref{affine}. The other three lines follow by direct expansion. Hence $Q=L(X-K)$ for a finite sum $L$.

Now $\kappa(T_{ij})=T_{ji}$ and $\kappa(F_{ij})=X^jY^i=q^{ij}F_{ji}$. The table satisfies
\begin{equation}\label{sym}
 q^{ij}\kappa(D_{ij})=p^{-1}q^{-4}D_{ji}.
\end{equation}
For the four off-diagonal pairs it suffices to check $(i,j)=(2,0),(3,0),(2,1),(3,1)$. The left sides are $T_{03}T_{02},-T_{03},p^{-1}T_{21},I$, respectively. At $(1,1)$ the left side is $-q^{-1}(p^{-1}T_{21}+q^{-1}T_{12})T_{11}$, and at $(2,2)$ it is $-(1+p^{-1})I$. These are exactly the right sides. Thus $\kappa(Q)=p^{-1}q^{-4}Q$. Applying $\kappa$ to the first factorization gives $Q=pq^4\kappa(L)(Y-K)$.
\end{proof}

Choose a unit scalar $\tau$ with $\tau^2=p^{-1}q^{-4}$. Then $\kappa(\tau Q)=\tau Q$. Consequently
\[
 P=M(\tau Q)M^{-1},\qquad CPC=P,\qquad P(Mf)=0.
\]
The last identity follows from \eqref{tworels} and Lemma~\ref{factor}. It follows that $P$ kills $\Rea(Mf)$ and $\Ima(Mf)$. Normalize either nonzero component to obtain a real unit window $h\in\cS^1_1(\R)$. It remains to determine the support of $P$.

\section{All 33 coefficients are nonzero}\label{nonzero}
Since $\vartheta$ has degree three, $1,\alpha,\beta$ are rationally independent. In particular
\begin{equation}\label{phases}
 A^aB^b\ne\pm1\quad\text{for }(a,b)\in\Z^2\setminus\{(0,0)\}.
\end{equation}
We use only \eqref{phases} and the unit moduli of $A$ and $B$.

\begin{lemma}\label{support}
In the ordered expansion $D_{ij}=\sum_{m,n}d_{ijmn}U^mV^n$, the nonzero coefficients occur exactly at the indices \eqref{indices}.
\end{lemma}
\begin{proof}
The three constant entries of the table are nonzero since $p\ne-1$. Each of the four entries with $i+j=3$ has three nonzero coefficients. The remaining entries are quadratic. For two linear factors we use $VU=-UV$ to get
\[
 (aI+bU+cV)(dI+eU+kV)
 =adI+(ae+bd)U+(ak+cd)V+beU^2+(bk-ce)UV+ckV^2.
\]
In $D_{20}=T_{30}T_{20}$, the coefficients of $U,V$ in the first factor are those in the second multiplied by $B^{-1},A$, respectively. Neither multiplier equals $-1$, and they are distinct by \eqref{phases}. Thus all six coefficients survive. The same holds for $D_{02}$ by \eqref{sym}, since $\kappa$ interchanges $U$ and $V$.

For $D_{11}$ let $x=(AB)^{-1}$ and $y=AB$. Removing the factor $-q^2$, the product is
\[
 \big[5(p+q)I+3(1+q)(B^{-1}xU+AyV)\big]\big[5I+3xU+3yV\big].
\]
Its constant and square terms are nonzero because $p+q\ne0$ and $1+q\ne0$. The mixed coefficient is $9(1+q)xy(B^{-1}-A)\ne0$. Cancellation in either linear coefficient would force $|p+q|=|1+q|$. But
\[
 |p+q|^2-|1+q|^2=\frac{(p-1)(p-q^2)}{pq}\ne0.
\]
Indeed $p=A B^{-1}$ and $p/q^2=A^{-7}B^5$ are different from one by \eqref{phases}. This accounts for every entry.
\end{proof}

\begin{proof}[Completion of the proof of Theorem~\ref{main}]
The ordered monomial $U^mV^nF_{ij}$ has displacement $mu+nv-i\zeta-j\eta$. The first coordinate $m-i\alpha-j\beta$ determines $m,i,j$ by rational independence, and the second then determines $n$. Applying the invertible map $S$ gives \eqref{points}, so no terms merge. The three quadratic, four linear, and three constant entries yield $3\cdot6+4\cdot3+3=33$ points.

The coefficient at $p_{ijmn}$ is
\[
 c_{p_{ijmn}}=\tau d_{ijmn}(5\lambda)^i(5\bar\lambda)^j
   \exp\!\left(\pi\ii\sum_{a<b}\sigma(w_a,w_b)\right),
 \qquad (w_1,w_2,w_3,w_4)=(mu,nv,-j\eta,-i\zeta).
\]
It is nonzero by Lemma~\ref{support}. The symmetry of the coefficients follows from $CPC=P$ in the formal algebra. This proves \eqref{relation}.
\end{proof}

\subsection{A real equation with six translations}
For $k=i+j$ and $d=m+n$ put $x_{kd}=(d-k(\alpha+\beta))/2$ and let $\Omega_{kd}$ be the set of second coordinates in \eqref{points} at these indices. Rational independence gives six distinct $x_{kd}$. The map $(i,j,m,n)\mapsto(j,i,n,m)$ reverses the sign of the frequency. Its three fixed indices are $(1,1,0,0)$, $(1,1,1,1)$ and $(2,2,0,0)$. The remaining points form fifteen pairs.
\[
 \begin{array}{c|cccccc}
 (k,d) &(2,0)&(2,1)&(2,2)&(3,0)&(3,1)&(4,0)\\ \hline
 |\Omega_{kd}|&3&6&9&4&8&3
 \end{array}
\]
For $x=x_{kd}$ let $P_{kd}(t)=\sum_{\omega\in\Omega_{kd}}c_{(x,\omega)}e^{2\pi\ii\omega(t-x/2)}$.
The conjugate symmetry in \eqref{relation} makes each $P_{kd}$ a nonzero real-valued trigonometric polynomial. Thus
\[
 \sum_{k=2}^{4}\sum_{d=0}^{4-k}P_{kd}(t)h(t-x_{kd})=0.
\]
The equality holds everywhere for the continuous representative of $h$.

\begin{center}
\setlength{\unitlength}{1pt}
\begin{picture}(423,166)
\put(23.500,36.840){\color{black!16}\rule{285pt}{0.32pt}}
\put(17.000,37.000){\makebox(0,0)[r]{\small $-1$}}
\put(23.500,62.340){\color{black!16}\rule{285pt}{0.32pt}}
\put(17.000,62.500){\makebox(0,0)[r]{\small $-0.5$}}
\put(23.500,87.840){\color{black!40}\rule{285pt}{0.32pt}}
\put(17.000,88.000){\makebox(0,0)[r]{\small $0$}}
\put(23.500,113.340){\color{black!16}\rule{285pt}{0.32pt}}
\put(17.000,113.500){\makebox(0,0)[r]{\small $0.5$}}
\put(23.500,138.840){\color{black!16}\rule{285pt}{0.32pt}}
\put(17.000,139.000){\makebox(0,0)[r]{\small $1$}}
\put(36.501,16.000){\color{black!24}\rule{0.33pt}{144pt}}
\put(97.084,16.000){\color{black!24}\rule{0.33pt}{144pt}}
\put(157.668,16.000){\color{black!24}\rule{0.33pt}{144pt}}
\put(168.584,16.000){\color{black!24}\rule{0.33pt}{144pt}}
\put(229.168,16.000){\color{black!24}\rule{0.33pt}{144pt}}
\put(300.668,16.000){\color{black!24}\rule{0.33pt}{144pt}}
\put(64.310,12.000){\color{black!58}\rule{0.38pt}{4pt}}
\put(64.500,6.000){\makebox(0,0)[c]{\small $-1.5$}}
\put(135.810,12.000){\color{black!58}\rule{0.38pt}{4pt}}
\put(136.000,6.000){\makebox(0,0)[c]{\small $-1$}}
\put(207.310,12.000){\color{black!58}\rule{0.38pt}{4pt}}
\put(207.500,6.000){\makebox(0,0)[c]{\small $-0.5$}}
\put(278.810,12.000){\color{black!58}\rule{0.38pt}{4pt}}
\put(279.000,6.000){\makebox(0,0)[c]{\small $0$}}
\put(12.000,156.000){\makebox(0,0)[c]{\small $\omega$}}
\put(306.000,6.000){\makebox(0,0)[c]{\small $x$}}
\put(322.800,13.500){\color{black!35}\rule{0.4pt}{147pt}}
\put(375.000,151.000){\makebox(0,0)[c]{\small $x=x_{31}$}}
\put(375.000,135.000){\makebox(0,0)[c]{\small Detail at zero}}
\put(358.815,36.500){\color{black!30}\rule{0.37pt}{87pt}}
\put(344.000,44.840){\color{black!32}\rule{30pt}{0.32pt}}
\put(379.000,45.000){\makebox(0,0)[l]{\small $-0.01$}}
\put(344.000,79.840){\color{black!32}\rule{30pt}{0.32pt}}
\put(379.000,80.000){\makebox(0,0)[l]{\small $0$}}
\put(344.000,114.840){\color{black!32}\rule{30pt}{0.32pt}}
\put(379.000,115.000){\makebox(0,0)[l]{\small $0.01$}}
\put(36.666,71.299){\makebox(0,0){\color{refblue}$\bullet$}}
\put(36.666,88.000){\makebox(0,0){\color{refblue}$\bullet$}}
\put(36.666,104.701){\makebox(0,0){\color{refblue}$\bullet$}}
\put(97.249,62.948){\makebox(0,0){\color{refblue}$\bullet$}}
\put(97.249,79.649){\makebox(0,0){\color{refblue}$\bullet$}}
\put(97.249,96.351){\makebox(0,0){\color{refblue}$\bullet$}}
\put(97.249,113.052){\makebox(0,0){\color{refblue}$\bullet$}}
\put(157.833,71.299){\makebox(0,0){\color{refblue}$\bullet$}}
\put(157.833,88.000){\makebox(0,0){\color{refblue}$\bullet$}}
\put(157.833,104.701){\makebox(0,0){\color{refblue}$\bullet$}}
\put(168.749,37.448){\makebox(0,0){\color{refblue}$\bullet$}}
\put(168.749,54.149){\makebox(0,0){\color{refblue}$\bullet$}}
\put(168.749,70.851){\makebox(0,0){\color{refblue}$\bullet$}}
\put(166.349,87.302){\color{refblue}\rule{4.8pt}{0.5pt}}
\put(359.000,49.270){\makebox(0,0){\color{refblue}$\bullet$}}
\put(166.349,88.198){\color{refblue}\rule{4.8pt}{0.5pt}}
\put(359.000,110.730){\makebox(0,0){\color{refblue}$\bullet$}}
\put(168.749,105.149){\makebox(0,0){\color{refblue}$\bullet$}}
\put(168.749,121.851){\makebox(0,0){\color{refblue}$\bullet$}}
\put(168.749,138.552){\makebox(0,0){\color{refblue}$\bullet$}}
\put(229.333,45.799){\makebox(0,0){\color{refblue}$\bullet$}}
\put(229.333,62.500){\makebox(0,0){\color{refblue}$\bullet$}}
\put(229.333,79.201){\makebox(0,0){\color{refblue}$\bullet$}}
\put(229.333,96.799){\makebox(0,0){\color{refblue}$\bullet$}}
\put(229.333,113.500){\makebox(0,0){\color{refblue}$\bullet$}}
\put(229.333,130.201){\makebox(0,0){\color{refblue}$\bullet$}}
\put(300.833,20.299){\makebox(0,0){\color{refblue}$\bullet$}}
\put(300.833,37.000){\makebox(0,0){\color{refblue}$\bullet$}}
\put(300.833,53.701){\makebox(0,0){\color{refblue}$\bullet$}}
\put(300.833,71.299){\makebox(0,0){\color{refblue}$\bullet$}}
\put(300.833,88.000){\makebox(0,0){\color{refblue}$\bullet$}}
\put(300.833,104.701){\makebox(0,0){\color{refblue}$\bullet$}}
\put(300.833,122.299){\makebox(0,0){\color{refblue}$\bullet$}}
\put(300.833,139.000){\makebox(0,0){\color{refblue}$\bullet$}}
\put(300.833,155.701){\makebox(0,0){\color{refblue}$\bullet$}}
\end{picture}
\par\smallskip
\begin{minipage}{.95\linewidth}\small
\textbf{Figure 1.} The 33 points of $\Lambda$. The detail enlarges the frequencies nearest zero at $x_{31}$, namely $\pm(1+3(\alpha-\beta))/2\approx\pm0.00878$.
\end{minipage}
\end{center}
\begin{remark}[Checking the algebra]
The ancillary script \texttt{check33.py} expands Table~\ref{blocks} with integer Laurent coefficients and checks the two cancellations, \eqref{sym} and the support. A separate Lean file verifies both common-multiple factorizations in an abstract ring under the commutation law, the definition of $T_{ij}$, and the affine identities in Section~\ref{algebra}. These optional checks do not verify the input theorem \eqref{input}. The proof of Theorem~\ref{main} requires no interval arithmetic for the reduction from four complex shifts to 33 real-window shifts.
\end{remark}

\section{Numerical evidence at five points}\label{numerical}
We consider the origin and two reflected pairs. Let
\[
 r=\frac{1-\sqrt2}{4},\qquad s=\frac{\sqrt3-1}{6},\qquad b=-\frac35(1+\ii),
\]
and define
\[
 T=\rho(1/2,1/2)+\rho(1/2,-1/2)+b\rho(r,s)+\bar b\rho(r,-s).
\]
$T$ is a real operator and acts by
\[
 Tg(t)=2\cos\!\big(\pi(t-1/4)\big)g(t-1/2)
 +\frac{6\sqrt2}{5}\cos\!\big(2\pi s(t-r/2)-3\pi/4\big)g(t-r).
\]
We use two real trial functions for this configuration, referred to as Candidate C in the ancillary data. The table reports the full-space relative residual $\mathcal E(g,\mu)=\|(T-\mu I)g\|_2/\|g\|_2$. The parameters $\mu$ are numerical inputs.
\begin{center}
\begin{tabular}{@{}lrl@{}}
\toprule
Trial function & $\mu$ & $\mathcal E(g,\mu)$ (approx.)\\\midrule
Hermite expansion & $-2.2827818676701392$ & $4.62\cdot10^{-11}$\\
Gaussian sum & $-2.2827818676699499268791416719$ & $7.34\cdot10^{-20}$\\\bottomrule
\end{tabular}
\end{center}

The first trial is $\sum_{n=0}^{1599}a_n h_n$, where $h_0(t)=2^{1/4}e^{-\pi t^2}$ and $\sqrt{n+1}h_{n+1}=(\sqrt\pi\,t-\partial_t/(2\sqrt\pi))h_n$. For a shift $(x,\omega)$ expand $\rho(\xi x,\xi\omega)$ in $\xi$ at zero to degree 439 and evaluate at one. Its generator is $-x\partial_t+2\pi\ii\omega t$. Up to the 440th application, its norm on the relevant Hermite span is at most $2\sqrt{\pi(x^2+\omega^2)}\sqrt{2040}<115$. Unitarity and Taylor's integral remainder bound the relative truncation error for all four terms by $4\cdot115^{440}/440!$.

The second trial is $g(t)=\sum_{j=-7680}^{7680}c_j e^{-625\pi(t-a-j/128)^2}$ with $a=-9/(8s)$. To reproduce the residual, expand the squared norm by the Gram matrix. With scalar products linear in the second argument, $\nu=\eta-\omega$ and real coefficients extended by zero, completing the square gives
\begin{align*}
 \la\rho(x,\omega)g,\rho(y,\eta)g\ra
 &=\frac{e^{-\pi\nu^2/1250+\pi\ii(x\eta-y\omega+2a\nu)}}{25\sqrt2}
 \sum_k e^{-625\pi(y-x+k/128)^2/2}C_k(\nu),\\
 C_k(\nu)&=\sum_j c_jc_{j+k}\,e^{\pi\ii\nu(2j+k)/128}.
\end{align*}
We used $|k|\le160$. For larger lags the Gaussian factor is below $10^{-130}$ since $|y-x|<0.61$, and $\sum_j|c_j|<500$. The displayed digits agree at 75 and 95 decimal digits of working precision. Both coefficient files and evaluation scripts are included as ancillary material.

Neither trial is an exact solution. For any polynomial times a Gaussian, division of its distinct shifts by the common Gaussian leaves exponential polynomials with distinct exponents. These are independent, as is seen by applying constant-coefficient differential operators that kill all but one exponent. The same independence holds for a nonzero finite sum of translates of a Gaussian by the no-zero-divisors argument in Section~\ref{common}. More generally, a small residual for one vector need not imply a nonzero kernel. The least cardinality for a real window remains open.

\begin{remark}[A limitation of the input construction]\label{rem:obstruction}
With the notation of Section~2, no invertible linear change of variables makes $\{0,\zeta,\zeta+u,\zeta+v\}$ invariant under frequency reflection up to translation. Indeed, pulling that reflection back would give an involution $R_0$ of determinant $-1$ preserving the group of differences $\Z u+\Z v+\Z\zeta$. This group is free of rank three. Hence $R_0$ induces an integral involution $B_0$ in these generators. The identity $R_0 L=L B_0$ for $L(a,b,k)=au+bv+k\zeta$ shows that $B_0$ preserves the kernel of $L$ over $\R$, spanned by $(-\alpha,-\beta,1)$. Thus $B_0$ acts by a sign on that vector. Rational independence of $1,\alpha,\beta$ forces the entire matrix to be the same sign times the identity, row by row. This contradicts $\det R_0=-1$. The argument concerns this construction only.
\end{remark}

\section*{Contributions and computational assistance}
The authors arrived independently at the realification principle in Theorem~\ref{realification}. V.O.\ recorded it in a manuscript dated 22 August 2026. M.F.\ obtained it on 18 December 2026. The authors subsequently learned of Podoliako's independent work \cite{Pod}. M.F.'s search produced the shifted 33-point construction. V.O.\ proposed using rational independence and the unit circle to prove nonvanishing without interval arithmetic.

Claude (Anthropic) assisted with the original draft and the search for common multiples, including the 33-term certificate. ChatGPT and Codex (OpenAI) assisted with the numerical investigation, the symmetric presentation of the relation, the calculation of elementary coefficients, the Python and Lean checks, and the revisions of the manuscript. The numerical experiments in Section~\ref{numerical} play no role in the proof of Theorem~\ref{main}.

\smallskip
\noindent\textbf{Funding.} The research of M.F.\ was funded in whole or in part by the Austrian Science Fund (FWF), \href{https://doi.org/10.5776/PAT5102224}{10.55776/PAT5102224}.

\medskip
\noindent{\small\textbf{Markus Faulhuber}, Faculty of Mathematics, University of Vienna, Austria\\
\texttt{markus.faulhuber@univie.ac.at}\par}
\smallskip
\noindent{\small\textbf{Vignon Oussa}, Department of Mathematics, Bridgewater State University, USA\\
\texttt{voussa@bridgew.edu}\par}
\end{document}